\documentclass[a4paper,10pt]{article}
\usepackage[utf8x]{inputenc}
\usepackage{amssymb}

\title{Products of   ${\rm U}(n)$ as Lagrangian submanifolds in  Grassmannians}
\author{ Nikolay A. Tyurin\\
BLTPh JINR (Dubna) and  MI RAS (Moscow)}

\date{}

\begin{document}

\maketitle

\begin{abstract} Using the ample divisor method we construct smooth lagrangian embedding of the product ${\rm U}(n)^{\times k}$ into  Grassmannian ${\rm Gr} (n, (k+1)n)$, endowed with a K\"ahler form by the Pl\"ucker embedding. By the very construction these Lagrangian submanifolds satisfy certain special properties; in particular it is Special Bohr - Sommerfeld with respect to a holomorphic section of ${\cal O}(2^k)$.

$$$$


\end{abstract}

Our main goal is to study the classification problem of Lagrangian submanifolds for the case of the complex Grassmannian ${\rm Gr}(r, n)$, considered as a real symplectic manifold. The symplectic form in our investigations is coming from the Pl\"ucker embedding: since ${\rm Gr} (r, n)$ can be embedded into the projective space $\mathbb{C} \mathbb{P}^N = \mathbb{P}(\Lambda^r \mathbb{C}^n)$ taking a standard Ka\"hler form $\Omega_{FS}$ and restricting it to the Grassmannian one gets a K\"ahler form on it, which can be regarded as a real symplectic form.

Our main method was presented in [1]: it is based on the observation that certain ample divisors correspond to  Lagrangian submanifolds in algebraic varieties, defined over complex number field $\mathbb{C}$. These divisors are not generic since they satisfy the following very special property. For an ample divisor $D$ from the complete linear system $\vert L_D \vert$ in an algebraic variety $X$ of complex dimension $n$ the holomorphic section $\alpha_D \in H^0(X, L)$, vanishing along $D$, defines a K\"ahler potential $\Psi_D$ on the complement $X \backslash D$ (running to infinity at $D$). Suppose that for our ample divisor  the corresponding K\"ahler potential admits global minimum which corresponds as a critical value to the critical subset  which is a smooth real submanifold of real dimension $n$ --- then it must be a Lagrangian submanifold  (see [1]). We call it  {\it ample divisor method}: in this framework algebraic geometry does really work in the classification problem of Lagrangian submanifolds in algebraic varieties.

The starting point for this article was made in [2], where we constructed in the Grassmannian  ${\rm Gr} (n, 2n)$ a smooth Lagrangian submanifold, isomorphic to the group ${\rm U}(n)$ as a smooth manifold. Moreover, there we proved that this Lagrangian submanifold is minimal (see [2]).

Now we state that this result can be generalized to the case of the Grassmannian ${\rm Gr}(n, (k+1)n)$, where the corresponding Lagrangian submanifold has the form
$$
\underbrace{{\rm U}(n) \times ... \times {\rm U}(n)}_{k} = {\rm U}(n)^{\times k}.
$$

To make the story more self  contained, we start with the main steps from [1] and [2].

First of all  recall once again the basis of the ample divisor method. Let $X$ be an algebraic variety over $\mathbb{C}$ and let $L \to X$ be an ample bundle  which exists by the very definition. Then it implies the existence of a K\"ahler form $\omega$ on $X$ compatible with the given complex structure,  such that on the integer cohomology level  $c_1(L) = [\omega] \in H^2(X, \mathbb{Z})$. This form can be constructed as follows: by the very definition it exists the level $k_0 \in \mathbb{N}$ such that for each $k \geq k_0$ the bundle  $L^k$ is very ample, which means that it is defined the embedding $\phi_k: X \to \mathbb{P}(H^0(X, L^k)^{\vee})$. Therefore if one chooses a standard Hermitian structure on $H^0(X, L^k)$ then one gets a standard Fubini - Study metric on its projectivization and hence the corresponding K\"ahler form $\Omega_{FS}$ on it. Lifting it to $X$ one gets the corresponding form $\omega_k = \phi_k^* \Omega_{FS}$, and since $c_1(L^k) = k \cdot c_1 (L) = [\omega_k]$, the form $\omega_k$ is divisible by $k$ as an integer form, so one gets a K\"ahler form $\omega = \frac{1}{k} \omega_k$
which yields $c_1(L) = [\omega] \in H^2(M, \mathbb{Z})$.

The K\"ahler form $\omega$ can be regarded as a real symplectic form on $X$, and thus it imposes the Lagrangian condition $\omega|_S \equiv 0$ on real $n$ dimensional submanifolds in $X$.

Any divisor $D$ from the complete linear system $\vert L^k \vert$ generates a K\"haler potential $\Psi_D$  on the complement $X \backslash D$  given by the expression
$$
\Psi_D = - {\rm ln} \vert \alpha_D \vert_h, \quad \quad {\rm d}({\rm I}({\rm d} \Psi_D)) = k \cdot \omega,
$$
 where $\alpha_D \in H^0(X, L^d)$ is a holomorphic section, vanishing along $D$, and the Hermitian structure $h$ on the line bundle $L^k \to X$ equals to the lifting of the Hermitian structure on ${\cal O}(1) \to \vert L^k \vert$, distinguished by the K\"ahler form $\Omega_{FS}$ (see f.e. [3]).

Now suppose that the K\"ahler potential $\Psi_D$ admits a finite critical value $c$ which corresponds to a critical subset $M_c$ which is smooth and has positive dimension. Then if we consider
$\omega$ as a real symplectic form on $X$ then $M_c$ is isotropic with respect to $\omega$; moreover if ${\rm dim}_{\mathbb{R}} M_c =n$, then
$M_c$ is Lagrangian with respect to $\omega$.

It can be directly proven: at each point of $M_c$ the differential ${\rm d} \Psi_D$ vanishes as a 1 - form on whole $X$ therefore the same happens for the 1 - form ${\rm I} ({\rm d} \Psi_D)$
at the same point, consequently the restriction ${\rm I} ({\rm d} \Psi_D)|_{M_c}$ identically vanishes so the same must hold for the differential of the restricted form.

  At the same time the geometric essence of that vanishing  is the following: the Weinstein skeleton $W(X \backslash D)$ of the compliment $X \backslash D$, induced by the divisor $D$, the corresponding K\"ahler potential $\Psi_D$ and  Liouville 1 - form $\lambda_D = \omega^{-1}({\rm I}({\rm d} \Psi_D))$,  by the very definition must contain $M_c$ as a smooth component, but each smooth  component of the skeleton must be isotropic. On the other hand, for each $D$ the skeleton $W(X \backslash D)$ is a CW - complex of dimension less or equal to $n$, whose homotopy type coincides with the complement $X \backslash D$, therefore the situation when $M_c$ has maximal possible dimension $n$ could occur  in the case when $c$ is the global minimum of $\Psi_D$ and  {\it a priori}
  no other finite  critical points could exist (below we show that it really happens when $M_c$ is a group such that $\Psi_D$ is invariant with respect to its action).

 On the other hand as it was proven in [5] a smooth  Lagrangian submanifold $M_c$ is contained by the Weinstein skeleton $W(X \backslash D)$ if and only of it is Special Bohr - Sommerfeld with respect to the corresponding holomorphic section $\alpha_D$. This means that if one takes the Hermitian connection $a_{{\rm I}}$ on $L^k$, uniquely determined by the compatibility condition with the holomorphic structure on $L^k$ (so in particular $\bar \partial_{a_{{\rm I}}} \alpha_D = 0$) and the equality $F_{a_{{\rm I}}} = 2 \pi \cdot \imath \cdot k \cdot \omega$, then the restriction $(L^k, a_{{\rm I}})|_{M_c}$ admits a covariantly constant section $\sigma_{M_c}$ (the standard Bohr - Sommerfeld condition), and the argument  of the complex function
 $$
 \frac{\alpha_D|_{M_c}}{\sigma_{M_c}}  \in C^{\infty} (M_c, \mathbb{C})
 $$
 must be constant (Special Bohr - Sommerfeld condition, see [5]). Moreover, by the very construction since the Hermitian norm of $\alpha_D$ is constant along $M_c$, being equal to ${\rm exp}(-c)$,  one gets that up to constant $\sigma_{M_c} =  \alpha_D|_{M_c}$.

A standard construction from the Bohr - Sommerfeld geometry  ''projects'' holomorphic sections from $H^0(X, L^k)$ to the smooth function space $C^{\infty}(M_c, \mathbb{C})$,
given by the attachment $\alpha \mapsto \frac{\alpha|_{M_c}}{\sigma_{M_c}}$, and this map is injective (see f.e. [4]).  In our situation this gives the following row of inclusions
$$
\tau_l : H^0(X, L^{kl}) \hookrightarrow C^{\infty}(M_c, \mathbb{C}), \quad \quad \tau_l (\alpha) = \frac{\alpha}{\alpha_D^{\otimes l}}|_{M_c},
$$
which is compatible with the Bohr - Sommerfeld condition.

This scheme is naturally decorated by series of interesting results, presented by D. Bykov and A. Kuzovchikov. First, in the article [8] one extends an old result of Bykov from  [7], stated that the complex full flag variety $F^n$ can be smoothly embedded as a Lagrangian submanifold into the direct product $(\mathbb{C} \mathbb{P}^{n-1})^{\times n}$. Namely, according to the famous Darboux - Weinstein theorem in the last ambient space one has a neighborhood ${\cal O}_{DW}(F^n)$ of this  Lagrangian submanifold which is symplectomorphic to an $\varepsilon$ - neighborhood
of the zero section in the cotangent bundle $T^* F^n$, and it is possible to construct a limiting procedure in such a way that tending to the limit one has a symplectic inclusion of
whole $T^* F^n$ to an open part of the ambient space $(\mathbb{C} \mathbb{P}^{n-1})^{\times n}$. In a forthcoming paper [9] the last construction is realized for another case:
there one takes the Lagragian embedding of the group ${\rm U}(n)$ into the Grassmannian ${\rm Gr} (n, 2n)$ and proves that the Darboux - Weinstein neighborhood of ${\rm U}(n)$ can be extended to an open of the last Grassmannian. Moreover, in this situation A. Kuzovchikov proves that the map $\tau_l$ is isometrical with respect to the canonical measure on the group ${\rm U}(n)$, and that tending to the limit $l \to \infty$ and completing the image with respect to the last measure one gets an isomorphism; certain beautiful physical consequences were found as well, see [9].

Coming back to the general situation with an ample divisor $D$ in algebraic variety $X$ let us note that these results can be derived if for the corresponding K\"ahler potential $\Psi_D$ the induced Liouville vector field
$$
\lambda_D = \omega^{-1}({\rm I}({\rm d} \Psi_D)) = {\rm grad} \Psi_D
$$
does not admit other singular points, being defined on the complement $X \backslash D$, than $M_c$ (thus necessarily  $c$ is the global minimum, which must exist in any case). If we suppose that it is the case, then 
   the trajectories of the flow, generated by $\lambda_D$, shall present the ray structure, characteristic for $T^* M_c$, while the function $\Psi_D$ itself shall present the standard Hamiltonian $H= \frac{1}{2}(\sum_{i=1}^n p_i^2) + c$. More formally, since the vector field $\lambda_D$ is Liouville, then the flow $\Phi^t_{\lambda_D}$ ''blow up'' the Darboux - Weinstein neighborhood ${\cal O}_{DW}$ in $X \backslash D$, rescaling the symplectic form, so if one compensates this change for $\omega$, then one gets a family of symplectomorphisms, such that in the limit the image of the blown up ${\cal O}_{DW}$ covers the open part of $X$.
    
The identification of the complement $X \backslash D$ with the cotangent bundle $T^* M_c$ can be exploited in both directions: f.e. one can relocate the complex structure ${\rm I}$ from the open part of the algebraic variety
to $T^* M_c$, which gives a non linear complex structure on $T^*M_C$, compatible  with the canonical symplectic structure; since the ratio $\frac{\alpha}{\alpha_D^{\otimes l}}$ is a holomorphic function on $X \backslash D$ it leads to extensions for certain subspaces in the function space $C^{\infty}(M_c, \mathbb{C}))$ by functions on $T^* M_c$, holomorphic with respect to this natural complex structure, etc.

 Let us illustrate the method, which was called {\it ample divisor method}, by examples. In what follows to make the notation shorter we will use the norm function $f_D = \vert \alpha_D \vert_h$ instead
 of $\Psi_D$ since the critical properties of these functions are almost the same.

 {\bf Example 0.} The first example deals with general case --- let ${\rm Gr} (r, n)$ be the Grassmann variety, consists of $r$ - dimensional subspaces in a fixed complex vector space $V_n$ of dimension $n$. Then the Pl\"ucker embedding can be peformed as follows: for any $r$ dimensional subspace $H \subset V_n$ one can fix a basis in $H$ formed by vectors $v_1, ..., v_r$, and then consider the corresponding matrix $A_H$ formed by the coordinates of $v_i$, listed in rows,  with respect to a fixed once and for all  basis in $V_n$. Then one has the corresponding ${\rm GL}(r, \mathbb{C})$ - principal bundle
 $$
 \pi: \{A_H \vert H \subset V_n \} \to {\rm Gr} (r, n),
 $$
 since every $G \in {\rm GL}(r, \mathbb{C})$ acting from the left $A_H \mapsto G \cdot A_H$ change the basis $v_1, ..., v_r$, leaving the span of $v_i$'s unchanged. Taking
 the $r$ - minors of $A$ we get the corresponding Pl\"ucker coordinates $\{ w_{i_1, ..., i_r} \}$, which distinguish the image of ${\rm Gr}(r, n)$ under the embedding to
 the projectivization  $\mathbb{C} \mathbb{P}^N$ of the vector space, spanned by all possible $w_{i_1, ..., i_r}$ such that $1 \leq i_1 < ... < i_r \leq r$ (see f.e. [3]).

 Consider the line bundle ${\cal O}(2) \to \mathbb{C} \mathbb{P}^n$ and take the divisor given by the equation
$$
D_0 = \{ \sum_{i_1<...< i_r} w_{i_1, ..., i_r}^2 = 0 \}.
$$
The corresponding norm function $f_{D_1}$ can be taken in the form
$$
f_{D_0} = \frac{ \vert \sum_{i_1<...< i_r} w_{i_1, ..., i_r}^2 \vert}{\sum_{i_1<...< i_r} \vert w_{i_1, ..., i_r} \vert^2},
$$
this function can not be greater than 1, therefore the value 1 is the critical --- it is global maximum of this function both on the projective space $\mathbb{C} \mathbb{P}^N$
and on our Grassmannian ${\rm Gr} (r, n)$. And it is not hard to see that this value is reached in the case when for the homogenous coordinates $ w_{i_1, ..., i_r}$ it exists
a common multiple such that after the rescaling all the coordinates used to be real. Therefore for our case we get for the critical value $c = 0$ (if we are speaking about the K\"ahler potential),
and the corresponding critical set $M_0 = {\rm Gr}_{\mathbb{R}}(r, n)$ --- the real part of our Grassmannian. The dimension is maximal possible, so we reestablish the well known fact
that this real Grassmannian is a lagrangian submanifold of the complex Grassmannian.

{\bf Example 1.} In [2] we reestablish another fact about the Grassmannian ${\rm Gr} (n, 2n)$ endowed with a symplectic form by the Plucker embedding. Now we take the following divisor
from the same line bundle ${\cal O}(2)$:
$$
D_1 = \{ w_{1, ..., n} \cdot w_{n+1, ..., 2n} = 0 \},
$$
so the corresponding $f_{D_1}$ reads as
$$
f_{D_1} = \frac{\vert  w_{1, ..., n} \cdot w_{n+1, ..., 2n} \vert}{\sum_{i_1<...<i_n} \vert w_{i_1, ..., i_n}\vert^2}
$$
Since we exclude the divisor $D_1$ in particular removing the Schubert cell $\{w_{1, ..., n} = 0 \}$, we can turn to the affine picture and consider the case when the matrix
$A$ is given in the form
$$
A = (E_n \vert A_0), \quad \quad A_0 \in {\rm GL} (n, \mathbb{C})
$$
since the determinant of $A_1$ is precisely $w_{n+1, ..., 2n}$ which is as well non trivial.

Now the point is that we can rewrite the function $f_{D_2}$ in the terms of our small matrix $A_0$. Namely,
for a quadratic matrix $A_0$ define the following sum
$$
F(A_0) = 1 + \sum_{k=1}^n \big( \sum_{I_k, J_k} \vert {\rm det} M_{I_k}^{J_k} \vert^2 \big),
$$
where $I_k, J_k \subset \{1, ..., n \}$ are ordered subsets of length  $k$  of the set of first $n$ natural numbers. Here  $M_{I_k}^{J_k}$ denotes a square submatrix of order $k \times k$ of our matrix $A_0$, which is given by the choice of rows with indexes   $I_k$ and columns with indexes  $J_k$. In other words, the function $F(A_0)$  equals to the sum of the squared modules of all possible minors of our matrix $A_0$ plus 1 (and the last one can be regarded as the minor of order 0).

Then our norm function $f_{D_1}$ has the form
$$
f_{D_1}  = \frac{\vert {\rm det} A_0 \vert}{F(A_0)},
$$
and we have to solve the variational problem on the global maximum of this expression on ${\rm GL}(n, \mathbb{C})$.  Then one can prove the following

{\bf Lemma ([2]).} {\it For any matrix $A_0$ of order $n \times n$ one has inequality
$$
F(A_0) \geq 2^n \vert {\rm det} A_0 \vert,
$$
and the equality takes place if and only if
$A_0 \in {\rm U}(n)$.}

{\bf Proof of Lemma.}  The function $F(A_0)$ possesses the following properties.

 First, evidently  $F(A_0^T) = F(A_0)$. Indeed, under the transposition the minors go to the minors, and the correspondence for matrices  $A_0$ and $A_0^T$ is one - to - one.

The second property is less evident: for any matrix $C \in {\rm U}(n)$ one has $F(C \cdot A_0) = F(A_0)$. To establish this fact one can note that if one considers the columns of our matrix $A_0$ as vectors $v_1, ..., v_n \in \mathbb{C}^n$, then the function  $F(A_0)$ is precisely the sum of the norms
$$
F(A_0) = 1 + \sum_{k=1}^n \big( \sum_{I_k} \vert v_{i_1} \wedge ... \wedge v_{i_k} \vert^2 \big),
$$
where $I_k = \{i_1, ..., i_k \}$ are ordered subsets of the set $\{1, ..., n \}$. Indeed, if one fixes in the matrix $A_0$ certain set of  $k$ columns, then all rank $k$ minors
of the matrix $A_0$ with the fixed set of these columns must be the coordinates of the wedge product $v_{i_1} \wedge ... \wedge v_{i_k}$, and the sum of their squared modules
must equal to the squared norm of the corresponding element in  $\Lambda^k \mathbb{C}^n$. But as it is well known a unitary operator $C \in {\rm U}(n)$
induces the corresponding unitary operators on all wedge powers $\Lambda^k \mathbb{C}^n$, which preserve the norm, thus it implies the invariance of  $F(A_0)$
with respect to the multiplication $A_0 \mapsto C \cdot A_0$.

Finally, since each matrix $A_0$ is presented in the form  $C_1 \cdot B \cdot C_2$, where $C_i$ are unitary, and $B$ is diagonal, then the first and the second properties implies that $F(A_0)$ always equals to  $F(B)$ for the corresponding diagonal matrix $B$. Indeed,
$$
F(A_0) = F(C_1 \cdot B \cdot C_2) = F(B \cdot C_2) = F(C_2^T \cdot B^T) = F(B).
$$
And it is evident that  $B = E_n$ if and only if our given  $A_0$ is unitary itself.

It follows that the desired inequality $F(A_0) \geq 2^n \vert {\rm det} A_0 \vert$ can be checked for diagonal $A_0$  only.

Let  $A_0 = {\rm diag} (\lambda_1, ..., \lambda_n)$ be a diagonal matrix of order $n \times n$. Then it is not hard to see that
$$
F(A_0) = 1 + \sum_{k=1}^n \big( \sum_{I_k} x_{i_1}^2 ... x_{i_k}^2 \big); \quad \quad \vert {\rm det} A_0 \vert = x_1 ... x_n,
$$
where $x_j = \vert \lambda_j \vert$. Here, as it was above,  $I_k = \{i_1, ..., i_k \}$ are all possible subsets from  $\{1, ..., n \}$ formed by $k$ numbers. But then evidently
$$
F(A_0) = \prod_{i=1}^n (1 + x_i^2),
$$
and the ratio  in our case splits into the product of rational functions of the form  $\frac{x_i}{1+ x_i^2}$ for each $i$. But the expression  $1+ x_i^2$
 is greater or equal to  $2 x_i$ for each  $x_i$, and the equality takes place if and only if $x_i = 1$. Then we get that the ratio
$$
\frac{\vert {\rm det} A_0 \vert}{F(A_0)} \leq \frac{1}{2^n}
$$
takes place for each matrix $A_0$, and the strict  equality is reached if and only if  $A_0 \in {\rm U}(n)$. This ends the proof of Lemma $\blacksquare$

Note that for our case the critical subset $M_c \subset {\rm Gr} (n, 2n)$ for the critical value $c = - {\rm ln} \frac{1}{2^n} = n \cdot {\rm ln} 2$
is naturally isomorphic to the image of the subset $\{ A_H = (U_0 \vert U_1) \vert U_i \in {\rm U}(n) \} \to {\rm Gr} (n, 2n)$ under the projection $\pi$;
it is not hard to see that the corresponding submanifold $S_U^1 \subset {\rm Gr} (n, 2n) $ has real dimension $n^2$ while the Grassmannian has the same complex dimension, therefore
we have constructed a smooth lagrangian submanifold.

{\bf Remark 1: absence of other finite critical points.} As it was already mentioned above  the K\"ahler potential $\Psi_{D_1}$ in {\bf Example 1} does not admit any other finite critical points except $S_U^1$. First, recall that for the case of the Bykov embedding
$F^n \hookrightarrow (\mathbb{C} \mathbb{P}^{n-1})^{\times n}$ one has established in [1] that it exists a K\"ahler potential on the product of the projective spaces such that the Lagrangian $F^n$ is the critical subset for the global minimum of this potential and no other finite critical points exist, --- it was done by the direct calculations (see Proposition 1.1 in  [1]). Now in Example 1 we have some special symmetry both for the K\"ahler potential $\Psi_{D_1}$ and for the critical subset $M_c = S_U^1 \subset {\rm Gr} (n, 2n)$: both are invariant under the natural action of ${\rm U}(n)$. Suppose that it exists another finite critical value $b > c$, the next one after $c$. Then the corresponding critical point or critical subset $M_b$ is ${\rm U}(n)$ - invariant as well (but possible it admits a stabilizer, being therefore of a smaller dimension); anyway $M_b$ is joined by finite trajectories of the gradient vector field $\lambda_{D_1}$ with the points of $M_c$.  The ${\rm U}(n)$ - invariance implies that if a single finite trajectory exists then one has at least $n$ - dimensional family of trajectories joining $M_c$ and $M_b$, since $M_c$ is $n$ - dimensional, therefore one should get a cell of dimension $n+1$ in the CW - complex $W({\rm Gr} (n, 2n) \backslash D_1)$ which is impossible.

It is not hard to see that this always happens in the case when the K\"ahler potential $\Psi_D$ is $G$ - invariant, $M_c \cong G$, and real dimension of the Lie group $G$ equals to $n$.

Now we are ready to present some new results, which generalize the material from [1] and [2], extending Example 1 to the case  when one gets not a single group ${\rm U}(n)$ but the direct products of the groups.

{\bf Example 2.} Consider now the Grassmannian ${\rm Gr} (n, 3n)$, take the line bundle ${\cal O}(4)$ and the divisor from the corresponding complete linear system given by the equation
$$
D_2 = \{ w_{1, ..., n}^2 \cdot w_{n+1, ..., 2n} \cdot w_{2n+1, ..., 3n} = 0 \},
$$
so  the corresponding norm function reads as
$$
f_{D_2} = \frac{\vert w_{1, ..., n}^2 \cdot w_{n+1, ..., 2n} \cdot w_{2n+1, ..., 3n} \vert}{(\sum_{1 \leq i_1, ..., i_n \leq 3n} \vert w_{i_1, ..., i_n} \vert^2)^2}
$$
(note that  the second degree at the first term violates the symmetry).

Again since we exclude $w_{1, ..., n} = 0$, the situation can be reduced to the case when one has the matrix $A_H = (E_n \vert A_1 \vert A_2)$ so we are going to solve the variational problem for $f_{D_2}$ in these circumstances.

Rewrite the last function in the form:
$$
f_{D_2} = \frac{ \vert w_{n+1, ..., 2n} \cdot w_{2n+1, ..., 3n} \vert}{\sum_{n< j_1 <... < j_n \leq 3n} \vert w_{j_1, ..., j_n} \vert^2} \cdot \frac{\sum_{n< j_1 <... < j_n \leq 3n} \vert w_{j_1, ..., j_n} \vert^2}{(\sum_{1 \leq i_1, ..., i_n \leq 3n} \vert w_{i_1, ..., i_n} \vert^2)^2} = f_1 \cdot f_2.
$$
We study the first term $f_1$ and the second term $f_2$ in the last expression separately.

Note that the first one includes the Pl\"ucker coordinates with the indices greater than $n$ only so the first term $f_1$ depends on the picture related to ''small'' Grassmannian ${\rm Gr} (n, 2n) \subset {\rm Gr} (n, 3n)$, defined in the given Grassmannian by the condition $H \subset V_{2n} \subset V_{3n}$, where $V_{2n}$ is the fixed subspace. Moreover for this part we have established in Example 1 that the maximal value is reached for the pairs $A_1, A_2 \in {\rm U}(n)$. It follows that the same global value is reached for the case when $A_H = (E_n \vert G U_1 \vert G U_2)$ where $G \in {\rm GL} (n, \mathbb{C})$ and $U_i \in {\rm U}(n)$.

What about the second term $f_2$? Again we can reformulate this one in terms of the joined matrix $A = (A_1 \vert A_2)$: consider the rows of this matrix as a set of vectors $v_1, ..., v_n$ in the complex vector space $V_{2n}$, then the numerator equals to the squared norm of $v_1 \wedge ... \wedge v_n$ in $\Lambda^n V_{2n}$ while the denominator is given (again!) as the sum
of   squared norms of $v_{i_1} \wedge ... \wedge v_{i_l}$ for each couple in each $\Lambda^l V_{2n}$, $l = 1, ..., n$. Therefore for each unitary matrix $C \in {\rm U}(2n)$, acting on $A$ from the right, the value of this ratio is the same:
$$
f_2(A \cdot C) = f_2(A).
$$
Thus we can choose a matrix $C \in {\rm U} (2n)$ such, that $A \cdot C$ would have  the ''quadratic form'': say the first $n$ columns of $A \cdot C$ are non trivial while all columns with numbers greater than $n$ are identically zero.  Then it is not hard to see, that the maximal value for this term is reached when $A \cdot C$ equals to $(U \vert 0_n)$ according to  the Lemma above. Going back to our matrix $A$ we get that the maximal value of second term $f_2$ is reached precisely when  the matrix $A = (A_1 \vert A_2)$ is formed by pairwise orthogonal rows normalized such that each row has norm 1.

 Combining these two answers to the variational problems for $f_1$ and $f_2$  we establish that the global maximum for the norm function $f_{D_2}$ is reached for the subset where $A_H$ has the form
 $$
 A_H = (E_n \vert \frac{1}{\sqrt{2}} U_1 \vert \frac{1}{\sqrt{2}} U(2)).
 $$
 Obviously  this subset is isomorphic to ${\rm U}(n) \times {\rm U}(n)$. More invariant form looks as follows  $A_H = (\sqrt{2} U_0 \vert U_1 \vert U_2)$; denote the corresponding Lagrangian submanifold as $S^2_U \subset {\rm Gr}(n, 3n)$.
   
{\bf Remark 2: birational projection.} The last form, describing our Lagrangian submanifold $S^2_U$, turns to be very familiar if one considers the case $n=1$: then it gives a description of a standard Liouville torus in the projective plane.  Indeed, for ${\rm Gr}(1, 3) = \mathbb{C} \mathbb{P}^2$ it is given by the condition $\{ \vert z_0 \vert^2 = 2 \vert z_1 \vert^2 = 2 \vert z_2 \vert^2 \}$ with respect to homogeneous coordinates $[z_0: z_1 : z_2]$, so that's it. More generally, anyway it exists  a birational map
 $$
 {\rm Gr} (n, 3n) \to {\rm Gr}(1, 3) = \mathbb{C} \mathbb{P}^2, \quad \quad \quad w_{in+1, ..., (i+1)n} = z_i,
 $$
 defined on the complement to the union of 3 Schubert cells; then our lagrangian submanifold  $S_U^2 \subset {\rm Gr} (n, 3n)$ does not intersect the removed cells and under the projections goes to the corresponding lagrangian torus $[\sqrt{2} {\rm det} U_0: {\rm det} U_1: {\rm det} U_2]$,
which is a Liouville torus with respect to the standard moment maps. From this point of view our construction looks like a non abelian version of a classical completely integrable system.

 If we would like to make the next step and consider the  Grassmannian ${\rm Gr} (n, 4n)$, can we guess what K\"ahler potential one should take for  the case?
Yes,  for ${\rm Gr} (n, 4n)$ the suitable divisor is given by the formula
$$
D_3 = \{ w_{1, ..., n}^4 \cdot w_{n+1, ..., 2n}^2 \cdot w_{2n+1, ..., 3n} \cdot w_{3n+1, ..., 4n} = 0 \},
$$
now it represents the complete linear system ${\cal O}(8)$. The resulting submanifold shall be given by the matrix $A_H = (2 U_0 \vert \sqrt{2} U_1 \vert U_2 \vert U_3)$,
where all $U_i \in {\rm U}(n)$, and therefore the corresponding Lagrangian submanifold is isomorphic to ${\rm U}(n) \times {\rm U}(n) \times {\rm U}(n)$.

It follows from the main theorem we would like to present as the result of the present article:

{\bf Theorem.} {\it The Grassmannian ${\rm Gr} (n, (k+1) n)$ endowed with the Kahler form by the Plucker embedding admits a smooth lagrangian submanifold which is isomorphic to the direct product ${\rm U}(n)^{\times k}$ of $k$ copies of group ${\rm U}(n)$.}

{\bf Proof:} by induction on $k$. The base step has been done for $k = 1$ in [2] (moreover, above we have checked it for $k = 2$).
Now let us turn to the case of general $k$. Take the line bundle ${\cal O}(2^k)$ and consider the divisor $D_k$ given by the formula
$$
D_k = \{ w_{1, ..., n}^{2^{k-1}} \cdot w_{n+1, ..., 2n}^{2^{k-2}} \cdot ... \cdot w_{jn+1, ..., (j+1)n}^{2^{k-j-1}} \cdot ... \cdot w_{(k-1)n, ..., kn} \cdot w_{kn+1, ..., (k+1)n} = 0 \}.
$$
The corresponding norm  function has the form
$$
f_{D_k} = \frac{\vert w_{1, ..., n}^{2^{k-1}} \cdot w_{n+1, ..., 2n}^{2^{k-2}} \cdot ... \cdot w_{jn+1, ..., (j+1)n}^{2^{k-j-1}} \cdot ... \cdot w_{(k-1)n, ..., kn} \cdot w_{kn+1, ..., (k+1)n} \vert}{(\sum_{1 \leq i_1 <...<i_n \leq (k+1)n} \vert w_{i_1, ..., i_n} \vert^2)^{2^{k-1}}};
$$
again excluding $D_k$ we can assume that  $A_H$ has the form
$$
A_H =(E_n \vert A_1 \vert ... \vert A_k), \quad A = (A_1 \vert ... \vert A_k),
$$
and we again can decompose $f_{D_k}$ as the product of the form $f_1 \cdot f_2$ where
$$
f_1 =  \frac{w_{n+1, ..., 2n}^{2^{k-2}} \cdot ... \cdot w_{jn+1, ..., (j+1)n}^{2^{k-j-1}} \cdot ... \cdot w_{(k-1)n, ..., kn} \cdot w_{kn+1, ..., (k+1)n} \vert}{(\sum_{n< j_1 <... < j_n \leq (k+1)n} \vert w_{j_1, ..., j_n} \vert^2)^{2^{k-2}}}
$$
and
$$
f_2 = \frac{(\sum_{n< j_1 <... < j_n \leq (k+1)n} \vert w_{j_1, ..., j_n} \vert^2)^{2^{k-2}}}{(\sum_{1 \leq i_1 <...<i_n \leq (k+1)n} \vert w_{i_1, ..., i_n} \vert^2)^{2^{k-1}}}.
$$
By the induction hypothesis for the first term $f_1$ the maximal value is reached on the subset given by the matrices
$$
A_H = (E_n \vert G U_1 \vert G U_2 \vert ... \vert G U_k), \quad \quad U_i \in {\rm U}(n), G \in {\rm GL}(n, \mathbb{C}).
$$
Consider the second term $f_2$.  Taking the matrix $A$ as in the case  $k=1$ above we can show that again $f_2(A \cdot C) = f_2 (A)$ for any $C \in {\rm U}(kn)$ and therefore
applying the same argument we establish that the global maximal value is reached when $A$ is formed by orthonormal rows. Summing up these results we  get that both the terms $f_1$ and $f_2$ reach the maximal values if the matrix $A_H$ which presents
the corresponding critical subset has the following form:
$$
A_H = (U_0 \vert 2^{- frac{1}{2}} U_1 \vert 2^{-1} U_2 \vert ... \vert 2^{-\frac{j}{2}} U_j \vert ... \vert 2^{- \frac{k-1}{2}} U_{k-1} \vert 2^{- \frac{k-1}{2}} U_k),
$$
where matrices $U_i \in {\rm U}(n)$.

It is obvious that the corresponding subset $S^k_U$ in the Grassmannian ${\rm Gr}(n, (k+1) n)$ is a smooth submanifold isomorphic to the direct product $({\rm U}(n))^{\times k}$, which ends the proof of the Theorem $\blacksquare$

The final remarks include the observation that as in the case above the restriction ${\cal O}(2^k)$ to $S^k_U$ has a covariant constant section $\alpha_{D_k}|_{S^k_U}$ of the constant norm, so the holomorphic sections from  $H^0({\rm Gr}(n, (k+1)n), {\cal O}(2^k \cdot l))$ can be evaluated over  $S^k_U$ as smooth complex valued functions as it was done above, so one could expect certain useful properties of such an attachment. Second, since the direct product $({\rm U}(n))^{\times k}$ carries a natural group structure thus the Remark 1 above about the absence of other finite critical values works. The last but not least, the Remark 2 above can be easily extended to the general case: one can consider a birational map
$$
{\rm Gr}(n, (k+1) n) \to \mathbb{C} \mathbb{P}^k, \quad \quad \quad  w_{in+1, ..., (i+1)n} = z_i,
$$
defined outside of a number of Schubert cells, where $[z_0: ... : z_k]$ are homogenous coordinates on the projective space $\mathbb{C} \mathbb{P}^k$. Then as above this map projects our Lagrangian submanifold  $S^k_U$ to a standard Liouville torus $T^k$, given by the standard completely integrable system on the projective space. Again,  one could try to realize certain non abelian analogy of a classical completely integrable system in terms of bundle valued commuting operators.

 $$
 $$

 {\bf References:}

$$
$$

[1]  N. A. Tyurin, {\it Ample Divisors and Lagrangian Submanifolds}, Proc. Steklov Inst. Math., 329 (2025), 217–231;

 [2]  N.A. Tyurin, {\it On a Minimal Lagrangian Embedding of {\rm U}(n) into the Grassmannian ${\rm Gr}(n-1, 2n-1)$ } , Proc. Steklov Inst. Math., 334 (2026), 327–335;

[3]  P. Griffits,  J. Harris, "Principles of algebraic geometry", NY Wiley, 1978;

[4]  A.L Gorodentsev, A.N. Tyurin, {\it Abelian lagrangian algebraic geometry}, Izvestiya RAS: math, 65: 3(2001), pp. 15 - 50;

 [5] N.A. Tyurin, {\it Special Bohr - Sommerfeld geometry},  Russian Math. Surveys, 80:2 (2025), 299–334;
 
 [7] D. Bykov, {\it  Haldane limits via Lagrangian embeddings},  Nuclear Phys. B,  855 (2012), pp. 100 - 127;
 
 [8] D. Bykov, A. Kuzovchikov, {\it The classical and quantum particle on a flag manifold},  Classical and Quantum Gravity, 41: 20 (2024);

[9] A. Kuzovchikov, {\it  Approximating sigma models on groups}, 	arXiv:2612.23916 [hep-th].

\end{document}